\documentclass[a4paper,oneside,11pt, reqno, psamsfonts]{amsproc}
\usepackage{graphicx}
\usepackage{float}
\usepackage{pstricks}
\usepackage{amscd}
\usepackage{amsmath}
\usepackage{amsxtra}
\usepackage[T1]{fontenc}
\usepackage[utf8]{inputenc}
\usepackage{lipsum}
\usepackage{tikz}
\usetikzlibrary{arrows}
\usetikzlibrary{calc}

\usepackage{amsfonts,amssymb,amsmath,amsthm}
\usepackage{url}
\usepackage{enumerate}

\newcommand{\strutstretchdef}{\newcommand{\strutstretch}{\vphantom{\raisebox{1pt}{$\big($}\raisebox{-1pt}{$\big($}}}}
\theoremstyle{plain}
\newtheorem{theorem}{Theorem}[section]

\newtheorem{lemma}[theorem]{Lemma}
\newtheorem{proposition}[theorem]{Proposition}
\newtheorem{corollary}[theorem]{Corollary}

\theoremstyle{definition}

\theoremstyle{remark}
\newtheorem{remark}[theorem]{Remark}

\numberwithin{equation}{section}

\newlength{\struh}
\newlength{\textminustop}
\strutstretchdef
\newcommand{\ran}{\mbox{ran}}

\newcommand{\rank}{\text{rank}\,}

\newcommand*{\supp}{\mathrm{supp}\,}

\usepackage{mathrsfs}
\usepackage{epsfig}
\usepackage[active]{srcltx}

\newcommand{\ncom}{\newcommand}
\ncom{\bq}{\begin{equation}}
\ncom{\eq}{\end{equation}}
\ncom{\beqn}{\begin{eqnarray*}}
\ncom{\eeqn}{\end{eqnarray*}}
\ncom{\beq}{\begin{eqnarray}}
\ncom{\eeq}{\end{eqnarray}}
\ncom{\nno}{\nonumber}
\ncom{\rar}{\rightarrow}
\ncom{\Rar}{\Rightarrow}
\ncom{\noin}{\noindent}
\ncom{\bc}{\begin{centre}}
\ncom{\ec}{\end{centre}}
\ncom{\sz}{\scriptsize}
\ncom{\rf}{\ref}
\ncom{\sgm}{\sigma}
\ncom{\Sgm}{\Sigma}
\ncom{\dt}{\delta}
\ncom{\Dt}{Delta}
\ncom{\lmd}{\lambda}
\ncom{\Lmd}{\Lambda}
\ncom{\eps}{\epsilon}
\ncom{\pcc}{\stackrel{P}{>}}
\ncom{\dist}{{\rm\,dist}}
\ncom{\sspan}{{\rm\,span}}
\ncom{\im}{{\rm Im\,}}
\ncom{\sgn}{{\rm sgn\,}}
\ncom{\ba}{\begin{array}}
\ncom{\ea}{\end{array}}
\ncom{\eop}{\hfill{{\rule{2.5mm}{2.5mm}}}}
\ncom{\eoe}{\hfill{{\rule{1.5mm}{1.5mm}}}}
\ncom{\eof}{\hfill{{\rule{1.5mm}{1.5mm}}}}
\ncom{\hone}{\mbox{\hspace{1em}}}
\ncom{\htwo}{\mbox{\hspace{2em}}}
\ncom{\hthree}{\mbox{\hspace{3em}}}
\ncom{\hfour}{\mbox{\hspace{4em}}}
\ncom{\hsev}{\mbox{\hspace{7em}}}
\ncom{\vone}{\vskip 2ex}
\ncom{\vtwo}{\vskip 4ex}
\ncom{\vonee}{\vskip 1.5ex}
\ncom{\vthree}{\vskip 6ex}
\ncom{\vfour}{\vspace*{8ex}}
\ncom{\norm}{\|\;\;\|}
\ncom{\integ}[4]{\int_{#1}^{#2}\,{#3}\,d{#4}}
\ncom{\inp}[2]{\langle{#1},\,{#2} \rangle}
\ncom{\Inp}[2]{\Langle{#1},\,{#2} \Langle}
\ncom{\vspan}[1]{{{\rm\,span}\#1 \}}}
\ncom{\dm}[1]{\displaystyle {#1}}

\begin{document}
\title[Subnormal Cauchy dual]{Subnormality of Cauchy duals of cyclic analytic $2$-isometries with finite rank defect}

\author[R. P. Sharma]{Rudra Pratap Sharma}
\author[S. Trivedi]{Shailesh Trivedi}


\address{Department of Mathematics, Birla Institute of Technology and Science, Pilani, Pilani Campus, Vidya Vihar, Pilani, Rajasthan 333031, India}
\email{p20240460@pilani.bits-pilani.ac.in, rpsharma037@gmail.com} 
 \email{shailesh.trivedi@pilani.bits-pilani.ac.in}


\thanks{The first author is supported by CSIR-JRF (Dec-24(ii)/EU-V), whereas the second author is supported through the OPERA (FR/SCM/03-Nov-2022/MATH), funded by BITS Pilani.}



\begin{abstract}
The Cauchy dual subnormality problem for $2$-isometries asks whether the Cauchy dual of a $2$-isometry is subnormal. In this paper, we give a complete solution of this problem for cyclic analytic $2$-isometries whose defect operator is of finite rank. Using the known fact that such $2$-isometries can be modelled as multiplication operators $\mathscr M_{z,\mu}$ on Dirichlet-type spaces $\mathcal{D}(\mu)$ with a finitely supported positive measure $\mu$, we show that if $\mu$ is supported on two points, then the Cauchy dual $\mathscr M_{z, \mu}'$ is subnormal if and only if the support points are antipodal. Furthermore, we show that $\mathscr M_{z, \mu}'$ is not subnormal when the support of $ \mu$ contains three or more distinct points.
\end{abstract}

\maketitle

\section{Introduction}

The Cauchy dual subnormality problem (CDSP in short) for $2$-isometries reflects an interesting connection between operator theory and harmonic analysis on semigroups. More precisely, it can be looked upon as a non-commutative analogue of the classical fact that the reciprocal of a Bernstein function is completely monotone (see \cite[Proposition 5.25]{RR}). This connection is also reflected in the theory of completely hyperexpansive operators, where the Cauchy dual of a completely hyperexpansive unilateral weighted shift is a subnormal contraction (see \cite[Proposition 6]{AA}). These observations
provide an ample motivation for investigating the subnormality of the Cauchy duals of operators in question.

Several affirmative results concerning the CDSP have been established for particular classes of operators. For instance, the Cauchy dual of a concave operator is hyponormal \cite{Sh-1}. The problem has also been resolved affirmatively for $\Delta_T$-regular $2$-isometries (see \cite[Theorem 3.4]{CB}) and for $2$-isometric operator-valued weighted shifts (see \cite[Theorems 2.5 and 3.3]{AC}). Nevertheless, the subnormality of the Cauchy dual is not guaranteed for every $2$-isometry. In fact, examples of $2$-isometric weighted shifts on directed trees and $2$-isometric composition operators have been constructed for which the corresponding Cauchy duals are not subnormal (see \cite[Examples 6.6 and 7.10]{AC}, \cite[Theorem 4.4]{AC1}). The $2$-isometries constructed in these examples were not cyclic and their defect operators were of infinite rank. Therefore, it is natural to inquire whether a cyclic analytic $2$-isometry with finite rank defect operator has subnormal Cauchy dual. In \cite{CGM}, the authors constructed a cyclic analytic $2$-isometry with rank of the defect operator being $2$ whose Cauchy dual is subnormal. On the other hand, \cite{MK} provides an example of a cyclic analytic $2$-isometry satisfying the same rank condition, but whose Cauchy dual is not subnormal. This brings us to the problem of classifying all cyclic analytic $2$-isometries with finite rank defect operator whose Cauchy dual is subnormal. A model theorem for such operators, given by \cite[Theorem 6.1]{CGM}, states that every cyclic analytic $2$-isometry $T$ for which the defect operator $\Delta_T := T^*T-I$ has finite rank is unitarily equivalent to the multiplication operator $\mathscr M_{z, \mu}$ on the Dirichlet type space $\mathcal D(\mu)$, where $\mu$ is a finitely supported positive measure on the unit circle $\mathbb T$, and $\operatorname{rank}(\Delta_T)= \text{Card}( \operatorname{supp}\mu).$ 
In this article, we use this model to investigate the subnormality of the
Cauchy dual of $\mathscr M_{z,\mu}$ for a finitely supported positive measure $\mu$ on $\mathbb T$. The main result of this paper which solves the CDSP completely for the aforementioned class of $2$-isometries is as follows:

\begin{theorem}\label{Main-thm}
	Let $n\geqslant 2$ be an integer and $\zeta_1,\ldots,\zeta_n$ be distinct points  on $\mathbb T.$ Let $\mu$ be a positive Borel measure on $\mathbb T$ of the form $\mu=\sum_{j=1}^n c_j\delta_{\zeta_j},$ where $c_1,\ldots,c_n$ are positive numbers and $\delta_{\zeta_j}$ is the Dirac measure at $\zeta_j$. Then the following statements hold:
	\begin{itemize} 
		\item[(i)]	If $n=2,$ then the Cauchy dual of the multiplication operator $\mathscr{M}_{z,\mu}$ on $\mathcal D(\mu)$ is subnormal if and only if $\zeta_2 = - \zeta_1$.
		\item[(ii)] If $n \geqslant 3$, then the Cauchy dual of the multiplication operator $\mathscr{M}_{z,\mu}$ on $\mathcal D(\mu)$ is not subnormal.
	\end{itemize}
\end{theorem}
Theorem \ref{Main-thm} generalizes \cite[Theorem 2.4]{CGM}, \cite[Theorem 1]{MK}		, \cite[Theorems 1.7, 1.8]{KPS} and \cite[Theorem 2.2]{JPS}.

We set below the notations used in this paper, and recall elementary facts pertaining to the $2$-isometries and Dirichlet type spaces. The cardinality of a non-empty set is denoted by $\text{Card}(X)$ and its closure is denoted by $\overline{X}$. Throughout this paper, all Hilbert spaces are assumed to be complex and separable. For a given Hilbert space $\mathcal H,$ let $\mathcal B(\mathcal H)$ be the space of all bounded linear operators on $\mathcal H.$ Let $T\in\mathcal B(\mathcal H)$ be left-invertible. Then  its \emph{Cauchy dual} is defined by $T' :=T(T^*T)^{-1}.$ This notion was introduced and studied in the context of left-invertible operators by Shimorin \cite{S}. 

Agler and Stankus \cite{Ag-St} introduced the class of $m$-isometries as a natural generalization of classical isometries. An operator $T\in\mathcal B(\mathcal H)$ is called an \emph{$m$-isometry}, if
$$
\sum_{k=0}^{m}(-1)^{k}
\binom{m}{k}T^{*k}T^k=0,
$$
where $m$ is a positive integer. In particular, $T$ is called a \emph{$2$-isometry} if
$T^{*2}T^2-2T^*T+I=0.$ It is well known (see \cite[Proposition 1.5]{Ag-St}) that every $2$-isometry is norm-increasing, i.e., $\|Tx\|\geqslant \|x\|$, for all  $x\in\mathcal H.$ Consequently, every $2$-isometry is left-invertible and its Cauchy dual is well-defined. Moreover, $T'^*T'=(T^*T)^{-1},$ and hence the Cauchy dual of a $2$-isometry is a contraction, i.e., $T'^*T'=(T^*T)^{-1}\leqslant I.$ If $T\in\mathcal B(\mathcal H)$ is either norm-increasing or a contraction, then its {\it defect operator} $\Delta_T$ is defined as follows:
\[\Delta_T := \begin{cases} T^*T-I, & \text{if $T$ is norm increasing};\\ I-T^*T, & \text{if $T$ is a contraction.}\end{cases}\]
Thus, the meaning of the defect operator $\Delta_T$ will be clear from the operator under consideration.

An operator $S\in\mathcal B(\mathcal H)$ is called \emph{subnormal} if there exist a Hilbert space $\mathcal K$ containing $\mathcal H$ and a normal operator $N\in\mathcal B(\mathcal K)$ such that $N(\mathcal H) \subseteq \mathcal H$ and $S=N|_{\mathcal H}$. Further, an operator $T\in\mathcal B(\mathcal H)$ is called \emph{cyclic} if there exists a non-zero vector $e \in\mathcal H$ such that $\overline{\operatorname{span}}\{T^ne:n\geqslant 0\}
=\mathcal H$. The vector $e$ is called a \emph{cyclic vector} for $T$. A cyclic subnormal operator $T$ is unitarily equaivalent to the multiplication operator $\mathscr M_{z,\nu}$ by the coordinate function $z$ on $\mathcal P^2(\nu)$, the closure of the polynomials in $L^2(\nu)$, for some positive Borel measure $\nu$ supported on the closed disc centred at $0$ with radius $\|T\|$. The reader is referred to \cite{{JB}, Co1} for a detailed study on the theory of subnormal operators. An operator $T\in\mathcal B(\mathcal H)$ is called \emph{analytic} if $\bigcap_{n\geq 0}T^n(\mathcal H)=\{0\}.$ 

Let $X$ be a locally compact Hausdorff space and let $\mu$ be a positive Borel measure on $X$. The \emph{support} of $\mu$, denoted by $\operatorname{supp}\mu$, is the closed set
$$\operatorname{supp}\mu=\left\{x\in X:\mu(U)>0\text{ for every open neighbourhood }U\text{ of }x \right\}.$$
The open unit disc, the closed unit disc and the unit circle in the complex plane $\mathbb C$ are denoted by $\mathbb D$, $\overline{\mathbb D}$ and $\mathbb T$, respectively. For a finite positive Borel measure $\mu$ on $\mathbb T$, its
Poisson integral is given by $P_\mu(z)=\int_{\mathbb T} \frac{1-|z|^2}{|\zeta-z|^2}\,d\mu(\zeta),$ $z\in\mathbb D.$ The associated \emph{Dirichlet-type space} $\mathcal D(\mu)$ is the space of functions $f\in \mathcal O(\mathbb D)$ for which
$$\int_{\mathbb D} |f'(z)|^{2}\, P_\mu(z)\, dA(z) < \infty,$$
equipped with the norm
$$\|f\|_{\mathcal D(\mu)}^2=\|f\|_{\mathcal H^2(\mathbb D)}^2+\int_{\mathbb D}|f'(z)|^2P_\mu(z)\,dA(z),$$
where $\mathcal O(\mathbb D)$ denotes the space of holomorphic functions on $\mathbb D$, $dA$ is the normalized Lebesgue area measure on $\mathbb D,$ and $\mathcal H^2(\mathbb D)$ is the Hardy space on $\mathbb D$. It follows from \cite[Theorem 3.6]{R} that the multiplication operator $\mathscr M_{z,\mu}$ by the coordinate function $z$ on $\mathcal D(\mu)$ is a bounded cyclic analytic $2$-isometry. Moreover, any cyclic analytic $2$-isometry can be realized as $\mathscr M_{z,\mu}$ on some $\mathcal D(\mu)$. 

\section{Cyclic subnormal contractions with finite rank defect}

In this section, we collect a few general properties of a cyclic subnormal contraction whose defect has finite rank. The results obtained in this section play a crucial role in the proof of Theorem \ref{Main-thm}. We proceed with the following proposition which relates the rank of the defect operator of a cyclic subnormal contraction with the support of its representing measure. 

\begin{proposition}\label{Supp-nu}
Let $T$ be a cyclic subnormal contraction on a Hilbert space $\mathcal{H}$, and suppose that
$n:=\operatorname{rank}(\Delta_T) < \infty$. Then $T$ is unitarily equivalent to $\mathscr M_{z,\nu}$ on $\mathcal{P}^2(\nu)$ for some finite positive Borel measure $\nu$ supported on  $\mathbb T  \cup  \{ \lambda_1, \lambda_2, \dots, \lambda_n \}$ where $\lambda_j$ are distinct and $|\lambda_j| < 1$ for all $j = 1, \ldots, n$.
\end{proposition}

\begin{proof}
Since $T$ is cyclic subnormal contraction, by \cite[Theorem 5.2]{Co1}, there exists a positive Borel measure $\nu$ supported on $\overline{\mathbb D}$ such that $T$ is unitarily equivalent to $\mathscr M_{z,\nu}$ on $\mathcal{P}^2(\nu)$. Hence, $\rank(\Delta_{\mathscr M_{z,\nu}}) = n$. Note that for $f,g \in \mathcal P^2(\nu)$,
\beq\label{Del-Mz}
\langle \Delta_{\mathscr M_{z,\nu}} f, g\rangle_{\mathcal P^2(\nu)}
&=&\int_{\overline{\mathbb D}}f(z)\overline{g(z)}\,d\nu(z)-\int_{\overline{\mathbb D}}
|z|^2f(z)\overline{g(z)}\,d\nu(z)\notag\\
&=&\int_{\overline{\mathbb D}}(1-|z|^2)f(z)\overline{g(z)}\,d\nu(z) \notag\\ 
&=& \int_{\overline{\mathbb D}}f(z)\overline{g(z)}\,d\rho(z),
\eeq
where $\rho$ is the positive measure given by $d\rho(z):=(1-|z|^2)d\nu(z)$. This allows us to define $V:\mathcal P^2(\nu)\to L^2(\rho)$ as $Vf=f$. Then $\ker V = \ker \Delta_{\mathscr M_{z,\nu}}$. Indeed by \eqref{Del-Mz}, $\|Vf\|_{L^2(\rho)}^2 = \|\Delta_{\mathscr M_{z,\nu}}^{1/2}f\|^2_{\mathcal{P}^2(\nu)}$, which yields $Vf=0$ if and only if $\Delta_{\mathscr M_{z,\nu}} f=0$. Therefore, by the first isomorphism theorem,
\beqn
\ran V \simeq \mathcal P^2(\nu)/\ker V \simeq \mathcal P^2(\nu)/\ker \Delta_{\mathscr M_{z,\nu}} \simeq \ran \Delta_{\mathscr M_{z,\nu}},
\eeqn
where $\simeq$ denotes the vector space isomorphism. Consequently, $\rank(V) = n$. Since $\mathcal P^2(\nu) \subseteq L^2(\rho)$ (as a set) and $\ran V$ is closed, it follows that $\ran V = \mathcal P^2(\rho)$. Thus, $\dim\mathcal P^2(\rho)=n.$

We claim that $\supp \rho$ contains exactly $n$ points. To see this, consider a polynomial $p(z)=a_0+a_1z+\cdots+a_nz^n$ and suppose that $p=0$ in $\mathcal P^2(\rho)$. Then $p(\lambda)=0$ for all $\lambda \in \supp\rho$. In fact, if $p(\lambda)\neq0$ for some $\lambda \in \supp\rho$, then by continuity of $p$ there exists an open neighborhood $U \subseteq \mathbb D$ of $\lambda$ such that $|p(z)|>\frac{|p(\lambda)|}{2}$ for all $z\in U$. This, in turn, gives
\[\int_{\mathbb D}|p(z)|^2\,d\rho(z) \geq \int_U|p(z)|^2\,d\rho(z) \geq \frac{|p(\lambda)|^2}{4}\rho(U)>0,\]
contradicting the fact that $p=0$ in $\mathcal P^2(\rho)$. Now suppose that $\{\lambda_1,\ldots,\lambda_{n+1}\} \subseteq \supp \rho$, and let $p=0$ in $L^2(\rho)$. Then 
$p(\lambda_j)=0$ for all $j=1,\ldots,n+1.$ Since $\deg p\leq n$, we obtain that 
$a_j=0$ for all $j=0,\ldots,n$. Consequently, $1,z,\ldots,z^n$ are linearly independent in $\mathcal P^2(\rho)$. This contradicts the fact that $\dim\mathcal P^2(\rho)=n.$ Thus, $\text{Card}(\supp\rho) \leqslant n$. Further, assume that $\text{Card}(\supp\rho) = m < n$, and let $\supp\rho = \{\lambda_1,\ldots,\lambda_m\}.$ Define $\Phi:\mathcal P^2(\rho) \to \mathbb C^m$
by $\Phi(f)	= (f(\lambda_1),\ldots,f(\lambda_m)).$ Clearly, $\Phi$ is linear. Also, $\Phi$ is injective. Indeed, if $\Phi(f)=0$ for some $f \in \mathcal P^2(\rho)$, then
$$\|f\|_{\mathcal P^2(\rho)}^2 = \sum_{j=1}^m |f(\lambda_j)|^2\rho(\{\lambda_j\}) =0,$$
which implies $f=0$ in $\mathcal P^2(\rho)$. Hence, $\dim\mathcal P^2(\rho)\leqslant m<n$, which again contradicts the fact that $\dim\mathcal P^2(\rho)=n.$ Thus, we conclude that 
\[\supp \rho = \{\lambda_1, \ldots, \lambda_n\}\ \text{ for some distinct }\ \lambda_j \in \overline{\mathbb D},\ j = 1, \ldots, n.\] 
This completes the verification of the claim.

Note that $\rho(\mathbb T) = 0$ yields $\lambda_j \in \mathbb D$ for all $j = 1, \ldots, n$. We claim that $\supp\nu\cap\mathbb D	= \{\lambda_1,\ldots,\lambda_n\}$. To see this, let $w \in \supp\nu\cap\mathbb D$ such that $w \ne \lambda_j$ for all $j = 1, \ldots, n$. Consider the open disk $D\Big(w,\frac{1-|w|}{2}\Big)$ centred at $w$ of radius $\frac{1-|w|}{2}$. Then 
\[c:= \inf\left\{1-|z|^2 : z \in D\Big(w,\frac{1-|w|}{2}\Big)\right\} > 0.\]
Since  $w \notin \supp\rho$, there exists a neighbourhood $G_w$ of $w$ such that $\rho(G_w) = 0$. Let $H_w := G_w \cap D\Big(w,\frac{1-|w|}{2}\Big)$. Note that $\nu(H_w) > 0$ as $w \in \supp\nu$. Thus, we have
\[0 = \rho(H_w) = \int_{H_w} d\rho(z) = \int_{H_w} (1-|z|^2)d\nu(z) \geqslant c\nu(H_w) > 0,\]
which is a contradiction, and thus, the claim stands verified. Further, as $\supp\nu\subseteq\overline{\mathbb D}$, we conclude that $\supp\nu \subseteq \mathbb T\cup \{\lambda_1,\ldots,\lambda_n\}.$ This completes the proof.	
\end{proof}	

The next proposition, which is of independent interest, facilitates us to compute the moments of the subnormal Cauchy dual of the multiplication operator $\mathscr M_{z,\mu}$ on $\mathcal D(\mu)$ at the cyclic vector $1$ with respect to the inner-product induced by the defect operator of $\mathscr M_{z,\mu}$. The following lemma is needed in the proof of this proposition.

\begin{lemma}\label{CD-cyclic}
Let $\mu$ be a finite positive Borel measure on $\mathbb T$. Then the Cauchy dual $\mathscr M'_{z,\mu}$ of the multiplication operator $\mathscr M_{z,\mu}$ on $\mathcal D(\mu)$ is cyclic with $1$ as a cyclic vector.
\end{lemma}

\begin{proof}
Note that for all $f\in \mathcal D(\mu)$,
$$
\langle \mathscr M_{z,\mu}f,1\rangle_{\mathcal D(\mu)}
=\langle zf,1\rangle_{\mathcal H^2(\mathbb D)}
+\int_{\mathbb D} (zf)' 1' P_\mu(z)\,dA(z)=0.
$$
Hence, $1$ is orthogonal to $\ran\, \mathscr M_{z,\mu}$, and therefore, $1\in\ker \mathscr M_{z,\mu}^*.$ Since $\ker \mathscr M_{z,\mu}^*$ is one dimensional \cite[Corollary 3.8]{R}, it follows that $\ker \mathscr M_{z,\mu}^* = \ker \mathscr M'^*_{z,\mu} = \mbox{span}\{1\}.$ Further, since $\mathscr M_{z,\mu}$ is analytic, by \cite[Corollary 2.8]{S} $\mathscr M'_{z,\mu}$ possesses the wandering subspace property. Thus, $1$ is a cyclic vector for $\mathscr M'_{z,\mu}$.
\end{proof}

\begin{proposition}
Let $\mu$ be a finite positive Borel measure on $\mathbb T$, and let the Cauchy dual $\mathscr M'_{z,\mu}$ of the multiplication operator $\mathscr M_{z,\mu}$ on $\mathcal D(\mu)$ be subnormal. Then there exists a finite positive Borel measure $\nu$ on $\overline{\mathbb D}$ such that 
\beqn
\left\langle\Delta_{\mathscr M_{z, \mu}}(I+\Delta_{\mathscr M_{z, \mu}})^{-1} \mathscr M_{z, \mu}'^m 1, \mathscr M_{z, \mu}'^n 1\right\rangle_{\mathcal D(\mu)} = \int_{\overline{\mathbb D}}z^m{\bar{z}}^n \,(1-|z|^2)d\nu(z).
\eeqn
\end{proposition}

\begin{proof}
By Lemma \ref{CD-cyclic}, $\mathscr M'_{z,\mu}$ is a cyclic subnormal operator with cyclic vector $1$. Therefore, by \cite[Theorem 5.2]{Co1}, there exist a finite positive Borel measure $\nu$ on $\overline{\mathbb D}$ and a unitary $U : \mathcal D(\mu) \to \mathcal P^2(\nu)$ such that $U \mathscr M_{z, \mu}'= \mathscr M_{z, \nu} U$. It follows from \cite[Theorem 5.2]{Co1} and Lemma \ref{CD-cyclic} that $U(1) = 1$. Hence, 
\beq\label{Mz-prime-mu-nu}
U \mathscr M_{z, \mu}'^n 1 = \mathscr M_{z, \nu}^n U1 = \mathscr M_{z, \nu}^n 1 = z^n.
\eeq
Also, note that 
\beq\label{Delta-mu-nu}
\Delta_{\mathscr M_{z, \mu}}(I+\Delta_{\mathscr M_{z, \mu}})^{-1} = I-\mathscr M_{z, \mu}'^* \mathscr M_{z, \mu}' = U^*(I-\mathscr M_{z, \nu}^* \mathscr M_{z, \nu})U. 
\eeq
Thus, we get 
\beqn
&&\left\langle\Delta_{\mathscr M_{z, \mu}}(I+\Delta_{\mathscr M_{z, \mu}})^{-1}\mathscr M_{z, \mu}'^m 1, \mathscr M_{z, \mu}'^n 1\right\rangle_{\mathcal D(\mu)}\\
&\overset{\eqref{Delta-mu-nu}, \eqref{Mz-prime-mu-nu}}=&\left\langle (I-\mathscr M_{z, \nu}^* \mathscr M_{z, \nu}) \mathscr M^m_{z, \nu} 1, \mathscr M^n_{z, \nu} 1\right\rangle_{\mathcal P^2(\nu)}\\
&=&\left\langle (I-\mathscr M_{z, \nu}^* \mathscr M_{z, \nu}) z^m, z^n\right\rangle_{\mathcal P^2(\nu)}
 = \int_{\overline{\mathbb D}}z^m{\bar{z}}^n \,(1-|z|^2)d\nu(z).
\eeqn
This completes the proof.
\end{proof}

In the following proposition, we provide an analytic model of the Cauchy dual $\mathscr M'_{z,\mu}$ of the multiplication operator $\mathscr M_{z,\mu}$ on $\mathcal D(\mu)$.
  
\begin{proposition}\label{rkhs-description}
Let $\mu$ be a finite positive Borel measure on $\mathbb T$. Then the Cauchy dual $\mathscr M'_{z,\mu}$ of the multiplication operator $\mathscr M_{z,\mu}$ on $\mathcal D(\mu)$ is unitarily equivalent to the operator of multiplication by $z$ on the reproducing kernel Hilbert space $\mathcal H(\kappa)$ of complex-valued holomorphic functions defined on the open disk $\mathbb D\Big(0,\frac{1}{r(\mathscr M_{z,\mu})}\Big)$, determined by the kernel
\beqn
\kappa(z,w)=\frac{1}{1-z\overline{w}}+\int_{\mathbb T}\frac{z\overline{w}}{(1-z\overline{\zeta})(1-\zeta\overline{w})(1-z\overline{w})}\,d\mu(\zeta),
\eeqn
where $z,w\in\mathbb D\Big(0,\frac{1}{r(\mathscr M_{z,\mu})}\Big)$ and $r(\mathscr M_{z,\mu})$ denotes the spectral radius of $\mathscr M_{z,\mu}$.
\end{proposition}

\begin{proof}
Note that $\mathscr M'_{z,\mu}$ is a left-invertible analytic operator on $\mathcal D(\mu)$. Therefore, by \cite[Corollary 2.14]{S}, $\mathscr M'_{z,\mu}$ is unitarily equivalent to the operator of multiplication by $z$ on the reproducing kernel Hilbert space $\mathcal H(\kappa)$ of $\ker \mathscr M'_{z,\mu}$-valued holomorphic functions defined on the open disk $\mathbb D\Big(0,\frac{1}{r(\mathscr M_{z,\mu})}\Big)$, determined by the kernel
\beqn
\kappa(z,w)=\sum_{m,n\geqslant 0}P_E \mathscr M_{z,\mu}^{*m} \mathscr M_{z,\mu}^n\big|_E\,z^m\overline w^{\,n},\quad z,w\in\mathbb D\Big(0,\frac1{r(\mathscr M_{z,\mu})}\Big),
\eeqn
where $E :=\ker \mathscr M_{z,\mu}^*$. Since $\ker \mathscr M_{z,\mu}^* = \mbox{span}\{1\}$ (see the proof of Lemma \ref{CD-cyclic}), it follows that the elements of $\mathcal H(\kappa)$ are complex-valued holomorphic functions defined on the open disk $\mathbb D\Big(0,\frac{1}{r(\mathscr M_{z,\mu})}\Big)$. Thus, in order to obtain the desired conclusion, it is now enough to determine the value of $P_E \mathscr M_{z,\mu}^{*m} \mathscr M_{z,\mu}^n\big|_E$. To this end, note that 
\beqn
P_E \mathscr M_{z,\mu}^{*m} \mathscr M_{z,\mu}^n 1 =  \langle \mathscr M_{z,\mu}^{*m} \mathscr M_{z,\mu}^n 1,1\rangle_{\mathcal D(\mu)} 1 = \langle z^n,z^m\rangle_{\mathcal D(\mu)}
\eeqn  
Let $z = re^{i\theta}$. Then for all $m,n \geqslant 1$, we have 
\beqn
\langle z^n,z^m\rangle_{\mathcal D(\mu)}
&=&\delta_{mn}+nm\int_{\mathbb D}z^{n-1}\overline z^{\,m-1}P_\mu(z)\,dA(z)\\
&=&\delta_{mn}+nm\sum_{k\in\mathbb Z}\widehat\mu(k)
\int_0^1r^{n+m-1+|k|}\,dr
\int_0^{2\pi}e^{i(n-m+k)\theta}\frac{d\theta}{\pi},
\eeqn
where $P_\mu(re^{i\theta})=\sum_{k\in\mathbb Z}r^{|k|}e^{ik\theta}\widehat\mu(k)$ and $\widehat\mu(k)=\int_{\mathbb T}\overline{\zeta}^{\,k}\,d\mu(\zeta).$
Since the integral $\int_0^{2\pi}e^{i(n-m+k)\theta}\frac{d\theta}{\pi}$ vanishes unless $k=m-n$, we obtain
\beqn
\langle z^n,z^m\rangle_{\mathcal D(\mu)}
&=&\delta_{mn}+2nm\,\widehat\mu(m-n)
\int_0^1r^{n+m-1+|m-n|}\,dr\\
&=&\delta_{mn}+\frac{2nm}{n+m+|m-n|}\widehat\mu(m-n)\\
&=&\delta_{mn}+\frac{2nm}{2\max\{n,m\}}\widehat\mu(m-n)\\
&=&\delta_{mn}+\min\{m,n\}\widehat\mu(m-n).
\eeqn
Further, since $\inp{z^n}{1}_{\mathcal D(\mu)} = 0$ for all $n \geqslant 1$, we get
\beqn
\kappa(z,w)&=&\sum_{m,n\geqslant 0}\langle z^n,z^m\rangle_{\mathcal D(\mu)}z^m\overline w^n\\
&=&\frac{1}{1-z\overline w}+\sum_{m,n\geqslant 1}\min\{m,n\}\widehat\mu(m-n) z^m\overline w^n\\
&=&\frac{1}{1-z\overline{w}}+\sum_{m,n\geqslant 1}\min\{m,n\}z^m\overline{w}^{\,n}
\left(\int_{\mathbb T}\overline{\zeta}^{\,m-n}\,d\mu(\zeta)\right)\\
&=&\frac{1}{1-z\overline{w}}+\int_{\mathbb T}\sum_{m,n\geqslant 1}\min\{m,n\}
z^m\overline{w}^{\,n}\overline{\zeta}^{\,m-n}\,d\mu(\zeta).
\eeqn
For fixed $\zeta\in\mathbb T$, put $x=z\overline{\zeta}$ and $y=\zeta\overline{w}$. Then
$$
\begin{aligned}
\sum_{m,n\geqslant 1}\min\{m,n\}x^my^n
&=\sum_{m\geqslant n\geqslant 1}nx^my^n+\sum_{n>m\geqslant 1}mx^my^n\\
&=\frac{1}{1-x}\sum_{n=1}^{\infty}n(xy)^n+\frac{y}{1-y}\sum_{m=1}^{\infty}m(xy)^m\\
&=\frac{xy}{(1-x)(1-xy)^2}+\frac{xy^2}{(1-y)(1-xy)^2}\\
&=\frac{xy}{(1-x)(1-y)(1-xy)}.
\end{aligned}
$$
Since $xy=z\overline{w}$, we obtain
$$\kappa(z,w)=\frac{1}{1-z\overline{w}}+\int_{\mathbb T}\frac{z\overline{w}}{(1-z\overline{\zeta})(1-\zeta\overline{w})(1-z\overline{w})}\,d\mu(\zeta).$$
This completes the proof.
\end{proof}

\begin{corollary} 
Let $T$ be a cyclic analytic $2$-isometry on a Hilbert space $\mathcal H$ such that $n := \operatorname{rank}(\Delta_T) < \infty$. Then there exist distinct $\zeta_1,\ldots,\zeta_n\in\mathbb T$ and $c_1,\ldots, c_n>0$ such that $T'$ is unitarily equivalent to the operator of multiplication by $z$ on the reproducing kernel Hilbert space $\mathcal H(\kappa)$, determined by the kernel 	
$$	\kappa(z,w)=\frac{1}{1-z\overline w}+ \sum_{j=1}^{n}\frac{c_jz\overline w}
	{(1-z\overline{\zeta_j})(1-\zeta_j\overline w)(1-z\overline w)},\ \ z,w\in\mathbb D\Big(0,\frac{1}{r(T)}\Big).	$$
\end{corollary}

\begin{proof} By  \cite[Theorem 5.1]{R}, $T$ is unitarily equivalent to $\mathscr M_{z,\mu}$ on a Dirichlet-type space $\mathcal D(\mu)$ for some finite positive Borel measure $\mu$ on $\mathbb T$. By \cite[Theorem 6.1]{CGM}, $\mu$ is supported at $n$ distinct points of $\mathbb T$. Thus
$$	\mu=c_1\delta_{\zeta_1}+\cdots+c_n\delta_{\zeta_n},\quad \zeta_1, \ldots, \zeta_n \in \mathbb T \text{ and } c_1, \ldots, c_n>0.$$
Hence, by Proposition \ref{rkhs-description}, $\kappa$ has the desired expression.
\end{proof}

\section{Proof of Theorem \ref{Main-thm}}

In this section, we present the proof of Theorem \ref{Main-thm}. The proof is divided into several steps in the form of lemmas. We begin with the following lemma whose first two parts are well known (see \cite{RS} and \cite{CGM}).

\begin{lemma}\label{Cauhy-dual-quotient}
Let $n$ be a positive integer and $\mu$ be a positive Borel measure on $\mathbb T$ of the form $\mu= \sum_{j=1}^n c_j \delta_{\zeta_j}$, where $c_j$ are positive numbers and $\zeta_j \in \mathbb T$ are distinct. Then the following statements are true:
\begin{itemize}
\item[(i)] There exist linearly independent vectors $k_{\zeta_j} \in \mathcal D(\mu)$ such that 
\[\inp{f}{k_{\zeta_j}} = f(\zeta_j)\ \text{ for all }\ f \in \mathcal D(\mu)\ \text{ and }\ j=1, \ldots, n.\]
\item[(ii)] $\ker\Delta_{\mathscr M_{z,\mu}}=\{f\in \mathcal D(\mu):f(\zeta_j)=0\ \text{ for all } j = 1, \ldots, n\}$.
\item[(iii)] $\ker\Delta_{\mathscr M_{z,\mu}} = \ker\Delta_{\mathscr M_{z,\mu}'}.$
\item[(iv)] Let $K := \Big(k_{\zeta_j}(\zeta_i)\Big)_{i,j=1}^n$ and $D_c := \begin{pmatrix}
c_1 & 0 & \cdots & 0 \\
0 & c_2 & \cdots & 0 \\
\vdots & \vdots & \ddots & \vdots \\
0 & 0 & \cdots & c_n
\end{pmatrix}$. Then $I+K D_c$ is invertible and $D_c(I+KD_c)^{-1}$ is positive definite.
\item[(v)] Equip $\operatorname{ran}\, \Delta_{\mathscr M'_{z,\mu}}$ with the following inner product:
\beq\label{new-inp-Mz}
\langle \Delta_{\mathscr M_{z, \mu}'}f,\, \Delta_{\mathscr M_{z, \mu}'}g \rangle_{_\sim}:=\langle \Delta_{\mathscr M_{z, \mu}'}f,\, g\rangle_{\mathcal D(\mu)},\quad f, g \in \mathcal D(\mu).
\eeq
Let $\widetilde{\mathscr M}'_{z,\mu}$ denote the operator on $\big(\operatorname{ran}\, \Delta_{\mathscr M'_{z,\mu}}, \inp{\cdot}{\cdot}_{_\sim}\big)$ given by 
\beq\label{Mz-tilde}
\widetilde{\mathscr M}'_{z,\mu}(\Delta_{\mathscr M'_{z,\mu}} f) = \Delta_{\mathscr M'_{z,\mu}} \mathscr M'_{z,\mu} f, \quad f \in \mathcal D(\mu).\eeq
Then $\widetilde{\mathscr M}'_{z,\mu}$ is unitarily equivalent to the operator $D_\zeta (I+K D_c)^{-1}$ on $\mathbb C^n$ equipped with the following inner product 
\beq\label{Cn-inp}
\inp{x}{y}' := y^* D_c(I+KD_c)^{-1} x, \quad x,y \in \mathbb C^n,  
\eeq 
where $A^*$ denotes the transpose conjugate of any matrix $A$, and  $D_\zeta := \begin{pmatrix}
\zeta_1 & 0 & \cdots & 0 \\
0 & \zeta_2 & \cdots & 0 \\
\vdots & \vdots & \ddots & \vdots \\
0 & 0 & \cdots & \zeta_n
\end{pmatrix}$.
\item[(vi)] The Hilbert adjoint of $D_\zeta (I+KD_c)^{-1}$ with respect to the inner product given by \eqref{Cn-inp}, is $D_{\zeta}^*(I+KD_c)^{-1}$. 
\end{itemize}   
\end{lemma}	

\begin{proof}
(i) It follows from \cite[Corollary 2.3]{RS} that the point evaluations at $\zeta_j$ are bounded on $\mathcal D(\mu)$ for all $j=1, \ldots, n$. Thus, there exist linearly independent vectors $k_{\zeta_j} \in \mathcal D(\mu)$ such that 
\[\inp{f}{k_{\zeta_j}} = f(\zeta_j)\ \text{ for all }\ f \in \mathcal D(\mu)\ \text{ and }\ j=1, \ldots, n.\]

(ii) This result is essentially contained in the proof of \cite[Theorem 6.1]{CGM}. We provide the details below for the sake of completeness. By \cite[Corollary 2.3]{RS}, for any $f\in \mathcal D(\mu)$, 
\beqn
\inp{\Delta_{\mathscr M_{z,\mu}}f}{f}= \sum_{j=1}^n c_j|\inp{f}{k_{\zeta_j}}|^2 = \left\langle \sum_{j=1}^n c_j f(\zeta_j) k_{\zeta_j}, f\right\rangle 
\eeqn
which yields
\beq\label{ran-f-desc}
\Delta_{\mathscr M_{z,\mu}}f = \sum_{j=1}^n c_j f(\zeta_j) k_{\zeta_j}.
\eeq
Consequently, $\ker\Delta_{\mathscr M_{z,\mu}}=\{f\in \mathcal D(\mu):f(\zeta_j)=0\ \text{ for all } j = 1, \ldots, n\}$. 
	
(iii) Observe that $\Delta_{\mathscr M_{z, \mu}'}=\Delta_{\mathscr M_{z, \mu}}(I+\Delta_{\mathscr M_{z, \mu}})^{-1}$ $=(I+\Delta_{\mathscr M_{z, \mu}})^{-1} \Delta_{\mathscr M_{z, \mu}}.$ Hence, \, $\ker \Delta_{\mathscr M_{z, \mu}}$ $ = \ker \Delta_{\mathscr M_{z, \mu}'}.$

(iv) Note that $D_c$ is invertible positive definite, and so is \(D_c^{-1}\). Since $K$ is positive semi-definite, it follows that $K+D_c^{-1}$ is invertible positive definite. Further, observe that 
\[I+KD_c = D_c^{-1}D_c+KD_c = (D_c^{-1}+K)D_c.\]
This shows that $I+K D_c$ is invertible. Also, from above we obtain
\[D_c(I+KD_c)^{-1}=(D_c^{-1}+K)^{-1}.\]
Since $K+D_c^{-1}$ is invertible positive definite, we conclude that $D_c(I+KD_c)^{-1}$ is positive definite.

(v) We first show that the operator $\widetilde{\mathscr M}'_{z,\mu}$ given by \eqref{Mz-tilde} is well defined. To prove this, it is enough to show that $\ker \Delta_{\mathscr M'_{z,\mu}}$ is invariant under $\mathscr M'_{z,\mu}$. Indeed,  in view of (iii), let $f\in \ker \Delta_{\mathscr M_{z,\mu}}$. Then $\Delta_{\mathscr M_{z,\mu}}f=0$, and hence, $(I+\Delta_{\mathscr M_{z,\mu}})^{-1}f=f.$ Thus,
$$\mathscr M'_{z,\mu}f=\mathscr M_{z,\mu}(I+\Delta_{\mathscr M_{z,\mu}})^{-1}f=\mathscr M_{z,\mu}f=zf.$$
Since, by (ii), $f(\zeta_j)=0$ for all $j=1,\ldots,n$, we have $\mathscr M'_{z,\mu}f\in\ker \Delta_{\mathscr M_{z,\mu}}.$ Consequently,
$\mathscr M'_{z,\mu}( \ker \Delta_{\mathscr M_{z,\mu}'}) \subseteq \ker \Delta_{\mathscr M_{z,\mu}'}.$
Hence $\widetilde{\mathscr M}'_{z,\mu}$ is well-defined. It follows from the proof of (iii) that $\text{rank}(\Delta_{\mathscr M_{z, \mu}'}) = n$. Now define $V : \big(\operatorname{ran}\, \Delta_{\mathscr M'_{z,\mu}}, \inp{\cdot}{\cdot}_{_\sim}\big) \longrightarrow (\mathbb C^{n}, \inp{\cdot}{\cdot}')$ by
$$V(\Delta_{\mathscr M_{z, \mu}'} f) = \begin{pmatrix}
		f(\zeta_1)\\
		\vdots\\
		f(\zeta_n)
\end{pmatrix}.
$$
It is easy to see that $V$ is well-defined. We show that $V$ is unitary. To this end, let $f \in \mathcal D(\mu)$ and $h := (I+\Delta_{\mathscr M_{z,\mu}})^{-1}f$. Then 
\beqn
f = h + \Delta_{\mathscr M_{z,\mu}}h \overset{\eqref{ran-f-desc}}= h + \sum_{j=1}^n c_j h(\zeta_j) k_{\zeta_j}.
\eeqn 
This yields
\beqn
\begin{pmatrix}
		f(\zeta_1)\\
		\vdots\\
		f(\zeta_n)
\end{pmatrix} = \begin{pmatrix}
		h(\zeta_1)\\
		\vdots\\
		h(\zeta_n) \end{pmatrix} + \begin{pmatrix}
		\sum_{j=1}^n c_j h(\zeta_j) k_{\zeta_j}(\zeta_1)\\
		\vdots\\
		\sum_{j=1}^n c_j h(\zeta_j) k_{\zeta_j}(\zeta_n)
\end{pmatrix} = (I+KD_c) \begin{pmatrix}
		h(\zeta_1)\\
		\vdots\\
		h(\zeta_n) \end{pmatrix}.
\eeqn
Consequently, we obtain
\beq\label{inverse-f-lambda}
\begin{pmatrix}
		(I+\Delta_{\mathscr M_{z,\mu}})^{-1}f(\zeta_1)\\
		\vdots\\
		(I+\Delta_{\mathscr M_{z,\mu}})^{-1}f(\zeta_n) \end{pmatrix} = \begin{pmatrix}
		h(\zeta_1)\\
		\vdots\\
		h(\zeta_n) \end{pmatrix} = (I+KD_c)^{-1}\begin{pmatrix}
		f(\zeta_1)\\
		\vdots\\
		f(\zeta_n) \end{pmatrix}.
\eeq
Now for $f,g \in \mathcal D(\mu)$, 
\beqn
\langle \Delta_{\mathscr M_{z, \mu}'}f,\, \Delta_{\mathscr M_{z, \mu}'}g \rangle_{_\sim} &=& \langle \Delta_{\mathscr M_{z, \mu}'}f,g\rangle_{\mathcal D(\mu)} = \langle \Delta_{\mathscr M_{z, \mu}}(I+\Delta_{\mathscr M_{z, \mu}})^{-1}f,\, g\rangle_{\mathcal D(\mu)}\\
&\overset{\eqref{ran-f-desc}}=& \left\langle\sum_{j=1}^n c_j (I+\Delta_{\mathscr M_{z, \mu}})^{-1}f(\zeta_j) k_{\zeta_j},\, g\right\rangle_{\mathcal D(\mu)}\\
&=& \sum_{j=1}^n c_j (I+\Delta_{\mathscr M_{z, \mu}})^{-1}f(\zeta_j) \overline{g(\zeta_j)}\\
&\overset{\eqref{inverse-f-lambda}}=& V(\Delta_{\mathscr M_{z, \mu}'}g)^* D_c (I+KD_c)^{-1} V(\Delta_{\mathscr M_{z, \mu}'}f)\\
&=& \inp{V(\Delta_{\mathscr M_{z, \mu}'}f)}{V(\Delta_{\mathscr M_{z, \mu}'}g)}'.
\eeqn
By rank nullity theorem, we conclude that $V$ is unitary. Further, for $f \in \mathcal D(\mu)$, we have
\beqn
V \widetilde{\mathscr M}'_{z,\mu}( \Delta_{\mathscr M'_{z, \mu}}f) &=& V(\Delta_{\mathscr M'_{z,\mu}} \mathscr M'_{z,\mu} f) = \begin{pmatrix}
		\mathscr M'_{z,\mu} f(\zeta_1)\\
		\vdots\\
		\mathscr M'_{z,\mu} f(\zeta_n) \end{pmatrix}\\
&=& \begin{pmatrix}
		\zeta_1 (I+\Delta_{\mathscr M_{z,\mu}})^{-1}f(\zeta_1)\\
		\vdots\\
		\zeta_n (I+\Delta_{\mathscr M_{z,\mu}})^{-1}f(\zeta_n) \end{pmatrix} \overset{\eqref{inverse-f-lambda}}= D_\zeta (I+KD_c)^{-1}\begin{pmatrix}
		f(\zeta_1)\\
		\vdots\\
		f(\zeta_n) \end{pmatrix}\\
&=& D_\zeta (I+KD_c)^{-1} V(\Delta_{\mathscr M_{z, \mu}'}f).
\eeqn
This proves that $\widetilde{\mathscr M}'_{z,\mu}$ is unitarily equivalent to the operator $D_\zeta (I+K D_c)^{-1}$ on $\mathbb C^n$ with respect to the inner product given by \eqref{Cn-inp}.

(vi) Let $L := D_{\zeta}(I+KD_c)^{-1}$ and $L^\dagger$ denote the Hilbert adjoint of $L$ with respect to the inner product given by \eqref{Cn-inp}. Then for $x,y\in\mathbb C^n$, we get
\beqn
y^*D_c(I+KD_c)^{-1}Lx = \langle Lx,y\rangle' = \langle x,L^\dagger y\rangle' = y^*(L^\dagger)^*D_c(I+KD_c)^{-1}x,
\eeqn
which, in turn, gives $D_c(I+KD_c)^{-1}L = (L^\dagger)^*D_c(I+KD_c)^{-1}$. Thus, we get
\beq\label{L-dagger}
L^*\big((I+KD_c)^{-1}\big)^* D_c = \big((I+KD_c)^{-1}\big)^* D_c L^\dagger.
\eeq
Observe that 
\beqn
\big((I+KD_c)^{-1}\big)^* &=& (I+D_cK)^{-1}=\big(D_c(I+KD_c)D_c^{-1}\big)^{-1}\\
&=& D_c(I+KD_c)^{-1}D_c^{-1}.
\eeqn 
Substituting the value of $L$ and $((I+KD_c)^{-1})^*$ in \eqref{L-dagger} we get, $L^\dagger=D_{\zeta}^*(I+KD_c)^{-1}.$ This completes the proof.
\end{proof}

\begin{lemma}\label{P2nu}
Let $n$ be a positive integer and $\nu$ be a positive Borel measure supported on $\overline{\mathbb D}$. Let $\mathscr M_{z,\nu}$ be the operator of multiplication by $z$ on $\mathcal	P^2(\nu).$ Assume that $\mathscr M_{z,\nu}$ is cyclic subnormal contraction such that $\Delta_{\mathscr M_{z,\nu}}$ has rank $n.$ Equip $\operatorname{ran}\Delta_{\mathscr M_{z,\nu}}$ with the following inner product:
\beq\label{P2nu-inp}
\langle\!\langle \Delta_{\mathscr M_{z, \nu}}f, \Delta_{\mathscr M_{z, \nu}}g\rangle\!\rangle := \langle \Delta_{\mathscr M_{z, \nu}} f,g\rangle_{\mathcal P^2(\nu)}, \qquad f, g \in \mathcal P^2(\nu ).
\eeq
Let $\widetilde{\mathscr M}_{z,\nu}$ denote the operator on the space $\big(\operatorname{ran}\Delta_{\mathscr M_{z,\nu}},\, \langle\!\langle \cdot, \cdot\rangle\!\rangle\big)$ given by 
\beq\label{Mz-P2nu}
\widetilde{\mathscr M}_{z,\nu}(\Delta_{\mathscr M_{z,\nu}}f ) := \Delta_{\mathscr M_{z,\nu}} \mathscr M_{z,\nu} f ,\qquad f \in \mathcal P^2(\nu).
\eeq
Then there exist positive numbers $a_j$ and distinct $\lambda_j \in \mathbb D,$ $j=1,\ldots,n,$ such that  $\widetilde{\mathscr M}_{z,\nu}$ is unitarily equivalent to the operator $D_\lambda$ on $\mathbb C^n$ equipped with the following inner product: 
\beq\label{Cn-inp-P2nu}
\inp{x}{y}_{D_a} := y^* D_a x, \quad x,y \in \mathbb C^n,
\eeq
where $D_\lambda := \begin{pmatrix}
		\lambda_1 & 0 & \cdots & 0 \\
		0 & \lambda_2 & \cdots & 0 \\
		\vdots & \vdots & \ddots & \vdots \\
		0 & 0 & \cdots & \lambda_n
	\end{pmatrix},\ D_a := \begin{pmatrix}
		a_1 & 0 & \cdots & 0 \\
		0 & a_2 & \cdots & 0 \\
		\vdots & \vdots & \ddots & \vdots \\
		0 & 0 & \cdots & a_n
	\end{pmatrix}$, and $A^*$ denotes the transpose conjugate of any matrix $A.$ Moreover, $D_{\lambda}$  is normal with respect to the inner product $\langle\cdot,\cdot\rangle_{D_a}.$
\end{lemma}	

\begin{proof}
For $f,g\in \mathcal P^2(\nu)$, it follows from \eqref{Del-Mz} that 
$$\langle \Delta_{\mathscr M_{z, \nu}} f,g\rangle_{\mathcal P^2(\nu)} = \int_{\mathbb D}f(z)\overline{g(z)}\,d\rho(z), \quad d\rho(z)=(1-|z|^2)d\nu(z).$$
By 	Proposition \ref{Supp-nu}, there exist positive numbers $a_j$ and distinct $\lambda_j \in \mathbb D,$ $j=1,\ldots,n,$ such that $\rho=\sum_{j=1}^{n}a_j\delta_{\lambda_j}.$
Thus, 
\beq\label{rho-nu}
\langle \Delta_{\mathscr M_{z, \nu}} f,f\rangle_{\mathcal P^2(\nu)} = \sum_{j=1}^{n}a_j|f(\lambda_j)|^2.
\eeq
This yields
$$\ker \Delta_{\mathscr M_{z, \nu}}=\{f\in \mathcal P^2(\nu):f(\lambda_j)=0,\ j=1,\dots,n\}.$$
Routine verification shows that $\mathscr M_{z,\nu}(\ker \Delta_{\mathscr M_{z,\nu}}) \subseteq \ker \Delta_{\mathscr M_{z,\nu}}$, which in turn establishes that $\widetilde{\mathscr M}_{z,\nu}$ is well-defined on $\big(\operatorname{ran}\Delta_{\mathscr M_{z,\nu}},\, \langle\!\langle \cdot, \cdot\rangle\!\rangle\big)$. Further, define
$W:\big(\operatorname{ran}\Delta_{\mathscr M_{z,\nu}},\, \langle\!\langle \cdot, \cdot\rangle\!\rangle\big) \to \mathbb (C^n, \inp{\cdot}{\cdot}_{D_a})$ by 
$$W(\Delta_{\mathscr M_{z, \nu}}f) :=
	\begin{pmatrix}
		f(\lambda_1)\\
		\vdots\\
		f(\lambda_n)
	\end{pmatrix}, \quad f \in \mathcal P^2(\nu).$$
It is easily verified that $W$ is well-defined. We now show that $W$ is unitary. To see this, for $f, g \in \mathcal P^2(\nu)$, let $x=W(\Delta_{\mathscr M_{z, \nu}}f)$ and $y=W(\Delta_{\mathscr M_{z, \nu}}g)$. Then
\beqn
\langle\!\langle  \Delta_{\mathscr M_{z, \nu}}f, \Delta_{\mathscr M_{z, \nu}}g\rangle\!\rangle &=& \langle \Delta_{\mathscr M_{z, \nu}} f,g\rangle_{\mathcal P^2(\nu)} \overset{\eqref{rho-nu}}=  \sum_{j=1}^{n}a_j f(\lambda_j)\overline{g(\lambda_j)} = y^*D_a x\\ 
&=& \big\langle W(\Delta_{\mathscr M_{z, \nu}}f),\, W(\Delta_{\mathscr M_{z, \nu}}g)\big\rangle_{D_a}.
\eeqn
By rank nullity theorem, we conclude that $W$ is unitary. Further, for any $f \in \mathcal P^2(\nu)$, we have
\beqn
W \widetilde{\mathscr M}_{z,\nu}(\Delta_{\mathscr M_{z, \nu}}f) = W(\Delta_{\mathscr M_{z, \nu}}\mathscr M_{z,\nu}f) = \begin{pmatrix}
		\lambda_1f(\lambda_1)\\
		\vdots\\
		\lambda_nf(\lambda_n)
	\end{pmatrix}
	=
	D_\lambda W( \Delta_{\mathscr M_{z, \nu}} f).
\eeqn
This establishes that $\widetilde{\mathscr M}_{z,\nu}$ is unitarily equivalent to $D_\lambda$. For the last part, let $D_{\lambda}^\dagger$ denote the Hilbert adjoint of $D_{\lambda}$ with respect to the inner product $\langle\cdot,\cdot\rangle_{D_a}$. Then routine calculations show that $D_{\lambda}^\dagger = D_\lambda^*$. Consequently, we get $D_{\lambda}D_{\lambda}^\dagger=D_{\lambda}^\dagger D_{\lambda}$. This completes the proof.
\end{proof}

\begin{lemma}\label{both Mz-unit-eq}
Let $n$ be a positive integer and $\mu$ be a positive Borel measure on $\mathbb T$ of the form $\mu= \sum_{j=1}^n c_j \delta_{\zeta_j}$, where $c_j$ are positive numbers and $\zeta_j \in \mathbb T$ are distinct. Let  the Cauchy dual $\mathscr M'_{z,\mu}$ of the multiplication operator $\mathscr M_{z,\mu}$ on $\mathcal D(\mu)$ be subnormal. Then $\widetilde{\mathscr M}'_{z,\mu}$, as given by \eqref{Mz-tilde}, is unitarily equivalent to $\widetilde{\mathscr M}_{z,\nu}$ as given by \eqref{Mz-P2nu}, for some finite positive Borel measure $\nu$ supported on $\overline{\mathbb D}$.
\end{lemma}

\begin{proof}
 By Lemma \ref{CD-cyclic}, $\mathscr{M}_{z,\mu}'$ is cyclic. Hence, by \cite[Theorem 5.2]{Co1}, there exists a finite positive Borel measure $\nu$ supported on $\overline{\mathbb D}$ and a unitary operator $U:\mathcal D(\mu)\to \mathcal P^2(\nu)$ such that $ U\mathscr{M}_{z,\mu}'=\mathscr{M}_{z,\nu}\, U.$ Consequently, we obtain 
\beq\label{Delta-unit-equ} 
U\Delta_{\mathscr{M}_{z,\mu}'} =\Delta_{\mathscr{M}_{z,\nu}} U.
\eeq
Define $\widetilde{U}:\big(\operatorname{ran}\, \Delta_{\mathscr M'_{z,\mu}}, \inp{\cdot}{\cdot}_{_\sim}\big) \longrightarrow (\operatorname{ran}\Delta_{\mathscr{M}_{z,\nu}}, \langle\!\langle \cdot, \cdot\rangle\!\rangle)$ by
$$\widetilde{U}(\Delta_{\mathscr M_{z, \mu}'} f)= \Delta_{\mathscr M_{z, \nu}}Uf, \qquad f \in \mathcal D(\mu).$$
Routine verification using \eqref{Delta-unit-equ} ensures that $\widetilde U$ is well-defined. Further, for $f,\, g \in \mathcal D(\mu)$, we have
$$
\begin{aligned}
	\langle\!\inp{\widetilde{U}(\Delta_{\mathscr M_{z, \mu}'} f)}{\widetilde{U}(\Delta_{\mathscr M_{z, \mu}'}g )}\!\rangle
	&=\langle\!\inp{{\Delta_{\mathscr M_{z, \nu}}} Uf}{{\Delta_{\mathscr M_{z, \nu}}}Ug}\!\rangle \\
	&\overset{\eqref{P2nu-inp}}=\inp{{\Delta_{\mathscr M_{z, \nu}}} Uf}{Ug}_{\mathcal P^2(\nu)}\\
	&=\inp{U{\Delta_{\mathscr M'_{z, \mu}}}f}{Ug}_{\mathcal P^2(\nu)}\\
	&=\inp{{\Delta_{\mathscr M'_{z, \mu}}}f}{g}_{\mathcal D_{(\mu)}}\\
	&\overset{\eqref{new-inp-Mz}}=\inp{{\Delta_{\mathscr M'_{z, \mu}}}f}{{\Delta_{\mathscr M'_{z, \mu}}g}}_{_\sim}.
\end{aligned}
$$	
This shows that $\widetilde{U}$ is a unitary operator. Moreover, for every $f \in \mathcal{D}(\mu),$ we obtain
$$
\begin{aligned}
	\widetilde{U}\widetilde{\mathscr M}'_{z,\mu}(\Delta_{\mathscr M'_{z,\mu}}f)
	&\overset{\eqref{Mz-tilde}}=\widetilde{U}(\Delta_{\mathscr M'_{z,\mu}}\mathscr M'_{z,\mu} f) = \Delta_{\mathscr M_{z,\nu}}U \mathscr M'_{z,\mu} f = \Delta_{\mathscr M_{z,\nu}}\mathscr M_{z,\nu}U  f\\
	&\overset{\eqref{Mz-P2nu}}=\widetilde{\mathscr M}_{z,\nu} (\Delta_{\mathscr M_{z,\nu}}Uf) = \widetilde{\mathscr M}_{z,\nu} \widetilde{U}( \Delta_{\mathscr M_{z, \mu}'} f).\\
\end{aligned}	
$$
Thus, the desired unitary equivalence follows.	
\end{proof}

Now we recall from \cite{C} the construction of the reproducing kernel for Dirichlet-type space associated with a finitely supported measure. Let $\zeta_1, \ldots,$ $\zeta_n$ be distinct points on $\mathbb T.$ Consider the positive Borel measure $\mu$ of the form $\mu=\sum_{j=1}^n c_j\delta_{\zeta_j},$ where $c_1, \ldots, c_n$ are positive numbers. Put $p(z)=\prod_{j=1}^n(z-\zeta_j).$ By the Riesz--Fej\'er theorem, there exist a polynomial $q(z)=\prod_{r=1}^n(z-\alpha_r)$ with $|\alpha_r|>1,$ and a constant \(d>0\) such that
$$|p(z)|^2+\sum_{j=1}^n c_j\left|\frac{p(z)}{z-\zeta_j}\right|^2=d|q(z)|^2,\qquad z \in \mathbb{T}.
$$
By \cite[Theorems 5.1 and 4.4]{C}, the reproducing kernel $\kappa_\mu(z,w)$ of $\mathcal D(\mu)$ is given by
\begin{equation}\label{2.14}
	\kappa_\mu(z,w)=\frac{O_\mu(z)\overline{O_\mu(w)}}{1-z\overline{w}}+\sum_{j=1}^n\alpha_j(w)f_j(z), \quad z,w \in \mathbb D, 
\end{equation}	
where 
\begin{equation}\label{2.15}
	 O_\mu(z)=\eta \frac{p(z)}{\sqrt d\,q(z)},\quad  f_j(z)=\frac{O_\mu(z)}{O_\mu'(\zeta_j)(z-\zeta_j)}, 
\end{equation}	 
$$
\begin{pmatrix}
	\overline{\alpha_1(w)}\\
	\vdots\\
	\overline{\alpha_n(w)}
\end{pmatrix}
=\Big(\langle f_i, f_j \rangle_{\mathcal D(\mu)} \Big)_{1 \leq i, j \leq n} ^{-1}
\begin{pmatrix}
	f_1(w)\\
	\vdots\\
	f_n(w)
\end{pmatrix},
$$
and $\eta \in \mathbb{T}$ such that $O_\mu(0) > 0.$

\begin{remark}\label{K}
Let $\mu=\sum_{j=1}^n c_j\delta_{\zeta_j}$ be the finitely supported measure on $\mathbb{T}$ considered above. Define $G := \big(\kappa_\mu(\zeta_i,\zeta_j)\big)_{i,j=1}^n.$ We observe that the matrix $K=\big(k_{\zeta_j}(\zeta_i)\big)_{i,j=1}^n$ appearing in Lemma \ref{Cauhy-dual-quotient} is precisely  $G.$ Indeed, by Lemma \ref{Cauhy-dual-quotient}(i) and using reproducing kernel property of $\kappa_\mu$, we get $k_{\zeta_j}(\zeta_i)=\kappa_\mu(\zeta_i,\zeta_j).$ Moreover, $O_\mu(\zeta_i)=0$ and
$f_j(\zeta_i)= \delta_{ij}.$ Thus, by  \eqref{2.14}, $\kappa_\mu(\zeta_i,\zeta_j)=\alpha_i(\zeta_j).$ Consequently, 
$K=G=\overline{\left( \big(  \,\langle f_i,f_j\rangle_{\mathcal D(\mu)}\big)_{i,j=1}^{n} \right)^{-1}}.$
\end{remark}

We now put all the pieces together and complete the proof of our main result, which is, Theorem \ref{Main-thm}.

\begin{proof}[Proof of Theorem \ref{Main-thm}]
Assume that the Cauchy dual $\mathscr{M}_{z,\mu}'$ of the multiplication operator $\mathscr{M}_{z,\mu}$ on $\mathcal{D}(\mu)$ is subnormal. Then by Lemma \ref{both Mz-unit-eq}, the operators $\widetilde{\mathscr M}'_{z,\mu}$ and $\widetilde{\mathscr M}_{z,\nu}$ as given by \eqref{Mz-tilde} and \eqref{Mz-P2nu}, respectively, are unitarily equivalent. Consequently, their matrix representations $D_\zeta (I+K D_c)^{-1}$ and $D_\lambda$, as obtained in Lemma \ref{Cauhy-dual-quotient}(v) and Lemma \ref{P2nu}, respectively, are unitarily equivalent. Note that $D_{\lambda}$ is normal. Hence, by Lemma \ref{Cauhy-dual-quotient}(vi), the normality of $D_\zeta (I+K D_c)^{-1}$ gives
\begin{equation}\label{normality}
	D_{\zeta}^*(I+KD_c)^{-1}D_{\zeta}=D_{\zeta}(I+KD_c)^{-1}D_{\zeta}^*. 
\end{equation}
Let $R:=(I+KD_c)^{-1}.$ Comparing the $(i,j)$-entries in \eqref{normality}, we obtain $\overline{\zeta_i}R_{ij}\zeta_j=\zeta_iR_{ij}\overline{\zeta_j}$ for all $i,j \in \{1, \ldots, n\}$.
Thus, 
\beq\label{Rij}
(\zeta_j^2-\zeta_i^2)R_{ij}=0\ \text{ for all }\ i,j \in \{1, \ldots, n\}.
\eeq 

Consider the undirected graph $\mathcal G_R = (V_R, E_R)$, where $V_R=\{1,\ldots,n\}$ and $\{i,j\} \in E_R$ if either $R_{ij}\neq0\text{ or } R_{ji}\neq0.$ We claim that $\mathcal G_R$ is connected. To see this, suppose on the contrary, that $\mathcal G_R$ is disconnected. Then there exists a nontrivial partition $\{J_1,\, J_2\}$ of $V_R$, that is, 
$$\{1,\ldots,n\}=J_1\cup J_2, \quad J_1\cap J_2 = \emptyset,$$
such that there is no edge between any $i \in J_1$ and $j \in J_2$. Let $M_{J_1} := \text{span}\{e_i : i \in J_1\}$ and $M_{J_2} := \text{span}\{e_j : j \in J_2\}$, where $e_j$ denotes the standard basis vector of $\mathbb C^n$. Then $R$ has the block diagonal representation
\[
R=
\begin{pmatrix}
R_{J_1}&0\\
0&R_{J_2}
\end{pmatrix}.
\] 
with respect to the decomposition $\mathbb C^n=M_{J_1} \oplus M_{J_2}$. Since $R$ is invertible, its inverse is also block diagonal, that is,
\[
R^{-1}=
\begin{pmatrix}
R_{J_1}^{-1}&0\\
0&R_{J_2}^{-1}
\end{pmatrix}.
\]
Note that $R^{-1}=I+KD_c$. It follows that $KD_c$ is block diagonal with respect to the decomposition $\mathbb C^n=M_{J_1} \oplus M_{J_2}$.
As $D_c$ is diagonal and all its diagonal entries are strictly positive, we obtain that $K$ is block diagonal with respect to the same decomposition. Now, by Remark \ref{K},
\[
K=\overline{\left(\big(\langle f_i,f_j\rangle_{\mathcal D(\mu)}
\big)_{i,j=1}^n\right)^{-1}}.
\]
Since $K$ is invertible and block diagonal, its inverse is also block diagonal. Hence $\langle f_i,f_j\rangle_{\mathcal D(\mu)}=0$ for all $i\in J_1,\ j\in J_2$. However, for \(i\neq j\), \eqref{2.15} and \cite[Lemma 4.3]{C} give
\[
\langle f_i,f_j\rangle_{\mathcal D(\mu)} = \frac{1}{O_\mu'(\zeta_i)O_\mu'(\zeta_j)
(1-\zeta_i\overline{\zeta_j})}\neq 0,
\]
which is a contradiction. Therefore, $\mathcal G_R$ is connected.

Let $j\in\{2,\ldots,n\}$ be arbitrary. Since $\mathcal G_R$ is connected, there exists a (shortest) path $1=i_0,\, i_1,\,\ldots,\,i_m=j$ joining $1$ and $j$. Along every edge of this path, \eqref{Rij} yields $\zeta_{i_r}=-\zeta_{i_{r-1}},\ r=1,\ldots,m$. Thus, the values of $\zeta_{i_r}$ alternate between $\zeta_1$ and $-\zeta_1$. As $j$ was arbitrary, we get
\beq\label{inclusion}
\zeta_j\in\{\zeta_1,- \zeta_1\}\ \text{ for all }\ j\in\{1,\ldots,n\}. 
\eeq

We now conclude the proof by considering the two cases. First, suppose that $n=2$. If $\mathscr M_{z,\mu}'$ is subnormal, then \eqref{inclusion} gives $\zeta_2 = - \zeta_1$. Conversely, if $\zeta_2 = - \zeta_1$, then by \cite[Theorem 2.4]{CGM}, $\mathscr M_{z,\mu}'$ is subnormal. This proves (i). Second, if $n \geqslant 3$, then \eqref{inclusion} contradicts the distinctness of $\zeta_1, \ldots,\zeta_n.$ Thus, in this case $\mathscr M'_{z, \mu}$ is not subnormal. This completes the proof.
\end{proof}

\medskip \textbf{AI Declaration}. ChatGPT (Basic) was used to perform routine calculations while forming the strategy. The manuscript is human generated, and authors take full responsibility of the all the results presented in the manuscript.


{}

\end{document}